\documentclass[10pt, reqno]{amsart}
\usepackage{amsmath, amssymb}
\usepackage{dsfont}
\usepackage{amscd}
\usepackage[mathscr]{euscript} 
\usepackage[all]{xy}
\usepackage{url}
\usepackage{stmaryrd}
\usepackage{comment}
\usepackage[retainorgcmds]{IEEEtrantools}

\usepackage{xcolor}
\usepackage[colorlinks=true]{hyperref}

\usepackage{graphicx}
\usepackage{mathtools}
\usepackage[dvipsnames]{xcolor}
\usepackage{centernot}
\usepackage{marvosym}
\usepackage{tikz}
\usepackage{tikz-cd}
\usetikzlibrary{calc, arrows.meta, positioning}
\usepackage{xspace}
\usepackage{bbm}
\usepackage[title]{appendix}

\usepackage{tkz-fct}
\usepackage{soul}
\usepackage{lineno}
\usepackage[T1]{fontenc}
\usepackage[utf8]{inputenc}

\usepackage[english]{babel}
\usepackage[autostyle]{csquotes}
\usepackage[shortlabels]{enumitem}

\usepackage[backend=bibtex,  sorting=nyt, style=alphabetic]{biblatex}
\allowdisplaybreaks 

\title[FAM measures and nilpotent groups]
{Nilpotence in definable groups and idempotent FAM measures}


\usepackage{orcidlink}

\author[D. M. HOFFMANN]{Daniel Max Hoffmann$^{\dagger}$\
\orcidlink{0000-0002-4514-269X}}
\thanks{$^{\dagger}$SDG. The author is supported
by the National Science Centre (Narodowe Centrum Nauki, Poland) 
grant no. 2021/43/B/ST1/00405,
and by the UW IDUB PSP no. 501-D110-20-0001381.}
\address{$^{\dagger}$
Instytut Matematyki\\
Uniwersytet Warszawski\\
Warszawa\\
Poland}
\email{daniel.max.hoffmann@gmail.com}
\urladdr{{https://sites.google.com/site/danielmaxhoffmann/}}

\date{\today}

\DeclareMathOperator{\stab}{Stab}

\DeclareMathOperator{\tp}{tp}

\newtheorem{theorem}{Theorem}[section]
\newtheorem*{maintheorem}{Theorem~\ref*{thm:main}}
\newtheorem*{maincor}{Corollary~\ref*{cor:gt}}

\newtheorem{lemma}[theorem]{Lemma}
\newtheorem{cor}[theorem]{Corollary}

\theoremstyle{definition}
\newtheorem{definition}[theorem]{Definition}

\theoremstyle{remark}
\newtheorem*{theorem*}{Theorem}
\newtheorem*{cor*}{Corollary}

\theoremstyle{definition}
\theoremstyle{definition}

\theoremstyle{definition}

\theoremstyle{remark}

\newtheorem{clm}{Claim}
\newtheorem*{clm*}{Claim}

\AtEndEnvironment{proof}{\setcounter{clm}{0}}
\newenvironment{clmproof}[1][\proofname]{\proof[#1]}{\endproof}

\makeatletter
\providecommand*{\cupdot}{%
  \mathbin{%
    \mathpalette\@cupdot{}%
  }%
}
\newcommand*{\@cupdot}[2]{%
  \ooalign{%
    $\m@th#1\cup$\cr
    \sbox0{$#1\cup$}%
    \dimen@=\ht0 %
    \sbox0{$\m@th#1\cdot$}%
    \advance\dimen@ by -\ht0 %
    \dimen@=.5\dimen@
    \hidewidth\raise\dimen@\box0\hidewidth
  }%
}

\providecommand*{\bigcupdot}{%
  \mathop{%
    \vphantom{\bigcup}%
    \mathpalette\@bigcupdot{}%
  }%
}
\newcommand*{\@bigcupdot}[2]{%
  \ooalign{%
    $\m@th#1\bigcup$\cr
    \sbox0{$#1\bigcup$}%
    \dimen@=\ht0 %
    \advance\dimen@ by -\dp0 %
    \sbox0{\scalebox{2}{$\m@th#1\cdot$}}%
    \advance\dimen@ by -\ht0 %
    \dimen@=.5\dimen@
    \hidewidth\raise\dimen@\box0\hidewidth
  }%
}
\makeatother

\def\Ind#1#2{#1\setbox0=\hbox{$#1x$}\kern\wd0\hbox to 0pt{\hss$#1\mid$\hss}
\lower.9\ht0\hbox to 0pt{\hss$#1\smile$\hss}\kern\wd0}

\def\notind#1#2{#1\setbox0=\hbox{$#1x$}\kern\wd0
\hbox to 0pt{\mathchardef\nn=12854\hss$#1\nn$\kern1.4\wd0\hss}
\hbox to 0pt{\hss$#1\mid$\hss}\lower.9\ht0 \hbox to 0pt{\hss$#1\smile$\hss}\kern\wd0}

\newcommand{\FC}{\mathfrak{C}}

\newcommand{\Av}{\mathrm{Av}}
\newcommand{\supp}{\mathrm{supp}}

\newcommand{\C}{\FC}
\newcommand{\Stabr}{\stab_{\mathrm r}}
\newcommand{\dd}{\,d}

\begin{document}

\begin{abstract}
Let $\mu$ be a global idempotent finitely approximated (fam) Keisler
measure on a definable group in an arbitrary theory.
We prove that an iterated commutator of length $k+1$ has positive
$\mu^{(k+1)}$-measure at the identity if and only if $\mu$
concentrates on a definable subgroup having a definable normal
subgroup of finite index and nilpotency class at most $k$.

We also prove a finite-extension transfer theorem for generic transitivity.
Together with earlier results for solvable groups, these yield
generic transitivity for fim idempotent measures with positive
commutator probability.
\end{abstract}

\maketitle

\section{Introduction}
\label{sec:intro}
This note occurs as a predecessor of \cite{HoffmannSOLVABLE} on the way of proving the Idempotent Measure Conjecture (IMC, cf. \cite{Artem_Kyle}, \cite{Artem_Kyle2}, \cite{CGK}, \cite{GHK}, \cite{HRz}). After noticing the relevance of techniques from \cite{Palacin}, we were able to prove IMC for virtually nilpotent definable groups. Then, we simplified the argument, removed the positive commutator description and proved IMC for virtually solvable groups in \cite{HoffmannSOLVABLE}. However, in our opinion, the positive commutator description is interesting on its own, and so we prepared this short note about it.
To illustrate how IMC can be deduced from the positive commutator we include a theorom on transfer of generic transitivity (i.e. IMC) under finite quotients and a corollary on that.

Let $G$ be a group definable in a monster model $\FC$ of an arbitrary
complete first-order theory. 
A measure is \emph{finitely approximated}, or \emph{fam},
if, for every formula, its values can be approximated uniformly
over the parameters by finite samples from a fixed small model.
The precise definition is given in Definition~\ref{def:fam-fim}.
Every fam measure is definable, so its Morley products with other definable measures are well-defined.
We write $\mu*\nu$ for the pushforward of the Morley product
$\mu_x\otimes\nu_y$ under $(x,y)\mapsto xy$, and call $\mu$
\emph{idempotent} if $\mu*\mu=\mu$.

We use left-normed commutators:
$$[a,b]=a^{-1}b^{-1}ab,\qquad w_1(x_1)=x_1,$$
$$w_{k+1}(x_1,\ldots,x_{k+1})=[w_k(x_1,\ldots,x_k),x_{k+1}].$$
For an integer $k\geq0$, put
$$d_k(\mu)=\mu^{(k+1)}(w_{k+1}=1).$$
Thus $d_1(\mu)$ is the probability that two elements commute.
We assign nilpotency class zero to the trivial group.

\begin{theorem}\label{thm:main}
Let $\mu\in\mathfrak{M}_G(\FC)$ be fam and idempotent, and let
$k\geq0$ be an integer. Then the following are equivalent:
\begin{enumerate}
\item $d_k(\mu)>0$;
\item there are definable subgroups $K\trianglelefteq R\leq G$
such that
$$\mu(R)=1,\qquad [R:K]<\infty,\qquad K\text{ is nilpotent of class at most }k.$$
\end{enumerate}
\end{theorem}

If $\mu$ is right-invariant under all of $G$ (e.g. as in \cite{Palacin}), 
the subgroup $R$ in the
conclusion must equal $G$: otherwise $R$ and a disjoint right
translate would both have measure one.

How does this relate to the research in classical mathematics?
Nilpotence is expressed by the vanishing of an iterated commutator.
A probabilistic version asks what algebraic structure can be recovered
when this identity holds on a set of positive measure. For infinite
groups, the answer depends on how the measure interacts with
multiplication.
Shalev proved that, for a finitely generated residually finite
group, a uniform positive lower bound for the probability of
a commutator identity in its finite quotients characterizes
virtual nilpotence of the corresponding class
\cite[Theorem~1.1]{Shalev}.
Tointon developed the study of commuting probability in infinite
groups using sequences of measures that measure subgroup indices
uniformly, including suitable random walks and almost-invariant
sequences \cite{Tointon2020}.
Martino, Tointon, Valiunas and Ventura extended this approach to
higher commutators: for finitely generated groups, positive
commutator probability under these sampling schemes yields a
nilpotent subgroup of finite index with the corresponding class
bound \cite[Theorems~1.5 and~1.6]{MTVV}.
They also obtained the analogous conclusion for profinite groups
with Haar measure, without a finite generation assumption
\cite[Theorem~1.19]{MTVV}.

Palac\'in placed related phenomena in a model-theoretic framework: a nilpotent subgroup with uniformly locally
finite quotient for definable groups with positive commutator
probability computed using a right-invariant measure
\cite[Theorem~3.4]{Palacin}.
For definable groups with finitely satisfiable generics, he proved
that genericity of the commutator yields a definable normal
nilpotent subgroup of finite index
\cite[Theorem~3.12]{Palacin}.

Our proof follows the centralizer and quotient induction used in
\cite[Theorem~2.9]{Palacin} (cf. \cite[Proposition~2.2]{Shalev} and \cite[Section~2]{MTVV}).
The required finiteness is supplied here by properties of the
measure. Lemma~\ref{lem:cosets} shows that the positive measures
of right cosets of a definable subgroup are all equal.
Moreover, if a definable subgroup $H$ has positive measure,
there is a definable subgroup $L$ of measure one such that
$[L:L\cap H]<\infty$.
Finite approximation and the separation property in
Lemma~\ref{lem:intersect} then reduce a definable family of
centralizers of uniformly positive measure to finitely many
classes modulo null symmetric difference. Together with
Lemma~\ref{lem:full}, this gives positive measure to their
intersection (Lemma~\ref{lem:positive}).
Tointon's theorem
\cite[Theorem~1.11]{Tointon2020} supplies
Lemma~\ref{lem:avoid}, which is used in the proof of
Lemma~\ref{lem:full}.
The coset lemma also has a connection with the
\emph{coset correct means} studied by Martino and Valiunas
\cite{MartinoValiunasCCM}. 
Similar techniques in this research direction 
might be found also in \cite{LevaiPyber2000}, \cite{HofmannRusso2012} and \cite{EberhardShumyatsky2024}.

The characterization from Theorem \ref{thm:main} gives a criterion for generic
transitivity. This application uses the stronger approximation
property of being a \emph{frequency interpretation measure},
or \emph{fim}: the uniformly approximating tuples can be chosen
from definable sets whose Morley probabilities tend to one.
Every fim measure is fam \cite[Remark~3.6]{CGK}.
For a fim idempotent measure $\mu$, generic transitivity is
equivalent to concentration on its type-definable right stabilizer
$$\Stabr(\mu)=\{g\in G:\mu*\delta_g=\mu\}$$
\cite[Proposition~3.37]{CGK}.

\begin{maincor}
Let $\mu\in\mathfrak{M}_G(\FC)$ be a fim idempotent measure.
If $d_k(\mu)>0$ for some integer $k\geq0$, then $\mu$ is
generically transitive.
\end{maincor}

A generically transitive fim idempotent measure is the unique
left-invariant and the unique right-invariant global measure
concentrating on its stabilizer \cite[Remark~3.39]{CGK}.
Consequently, Corollary~\ref{cor:gt} yields the conclusion of
the IMC for every fim idempotent measure
with positive commutator probability
\cite[Conjecture~1.3]{GHK}.
It follows from Theorem~\ref{thm:main} and the result for
virtually solvable groups in
\cite[Corollary~4.8]{HoffmannSOLVABLE}.

We also prove a finite-extension transfer theorem
(Theorem~\ref{thm:finite-extension}): if $N$ is a definable normal
subgroup of finite index in $G$, and every global fim idempotent
measure on $N$ is generically transitive, then the same holds
on $G$. Its proof uses preservation of fim under normalized
restriction to a definable set of positive measure
(Lemma~\ref{lem:positive-conditioning}), together with the
quotient-independence lemma from
\cite[Lemma~3.2]{HoffmannSOLVABLE}.
Combining this transfer theorem with the solvable-group case
\cite[Corollary~4.4]{HoffmannSOLVABLE} gives the proof of
Corollary~\ref{cor:gt} presented here.

Section~\ref{sec:fimtools} collects the measure-theoretic
preliminaries and proves the restriction lemmas.
Section~3 establishes the results on cosets and centralizers,
which are used in Section~\ref{sec:commutator} to prove
Theorem~\ref{thm:main}. Section~5 proves the finite-extension
transfer theorem and Corollary~\ref{cor:gt}.

\ \\ \\
\textbf{Use of AI.} The author used ChatGPT (GPT-6 Astra)
to assist in identifying examples,  developing proofs, and drafting the text. 
In particular, the AI suggested using techniques from \cite{Palacin} and \cite{Tointon2020},
and is responsible for 
the shape of the proof of Lemma \ref{lem:positive-conditioning}
and ideas behind the current version of the proof of Theorem \ref{thm:finite-extension}.
The author subsequently refined and streamlined the arguments and assumes full responsibility for the final content.

\section{Preliminaries}
\label{sec:fimtools}
We first record a consequence of Tointon's theorem on random
walks \cite{Tointon2020}, which will be used later:

\begin{lemma}\label{lem:avoid}
Let $H_1,\ldots,H_t$ be proper subgroups of a group $\Gamma$.
For every $\epsilon>0$, there is a finitely supported probability
measure $\mu$ on $\Gamma$ such that
$$\mu(H_i)\leq\frac12+\epsilon\qquad(1\leq i\leq t).$$
\end{lemma}

\begin{proof}
Choose $s_i\in\Gamma\setminus H_i$ for each $i$, and put
$\Gamma_0:=\langle s_1,\ldots,s_t\rangle$ and
$H_i':=\Gamma_0\cap H_i$. 
Let
$$W:=\{1,s_1,s_1^{-1},\ldots,s_t,s_t^{-1}\},
\qquad \nu:=\frac1{|W|}\sum_{g\in W}\delta_g.$$
Then $\nu$ is a symmetric, finitely supported probability
measure on $\Gamma_0$
whose support generates $\Gamma_0$, and $\nu(\{1\})>0$.
By \cite[Theorem~1.11]{Tointon2020},
$$\nu^{*n}(H_i')\longrightarrow\frac1{[\Gamma_0:H_i']}
\qquad(n\to\infty),$$
where the reciprocal of an infinite index is interpreted as zero.
Since $H_i'$ is proper, each limit is at most $1/2$.
There are only finitely many $i$, so we may choose $n$ such that
$\nu^{*n}(H_i')\leq1/2+\epsilon$ for every $i$.
Regard $\mu:=\nu^{*n}$ as a probability measure on $\Gamma$.
Moreover, $\mu$ is supported on the finite set $W^n$, as required.
\end{proof}

We work in a $\kappa$-saturated and strongly $\kappa$-homogeneous monster
model $\mathfrak C$ of a complete first-order (possibly many sorted) 
theory $T$, where $\kappa$ is a sufficiently big cardinal.  
A parameter set is \emph{small} if its cardinality
is below $\kappa$. The notation
$M\preceq\mathfrak C$ always refers to a small elementary submodel.
The variable tuples are finite.
All formulas and definable maps may have parameters; when a base model
is specified, it contains the parameters of the objects under discussion.

Write $\mathfrak M_x(A)$ for the space of Keisler probability measures
over $A$ in the variables $x$. We identify such a measure with its
regular Borel extension to $S_x(A)$ (cf. Section 7 in \cite{Guide_NIP}). 
For a partial type $\pi(x)$ over a small parameter set $A$, put
\[
 [\pi]=\{p\in S_x(A):\pi\subseteq p\}.
\]
A global measure $\mu$ is \emph{concentrated on} $\pi$ if
$\mu([\pi])=1$ on a Stone space containing the parameters of $\pi$. 
The support of $\mu\in\mathfrak M_x(A)$ is
\[
 \supp(\mu)=\{p\in S_x(A):\mu(\varphi)>0
                         \text{ for every }\varphi\in p\}.
\]
It is closed and has measure one.
If $G$ is a definable group, then
$\mathfrak M_G(A)$ denotes the measures concentrated on $G$.

A global measure $\mu\in\mathfrak M_x(\mathfrak C)$ is
\emph{$M$-invariant} if $b\equiv_M b'$ implies
$\mu(\varphi(x;b))=\mu(\varphi(x;b'))$ for every formula $\varphi$.
For such a measure define
\[
 F^{\varphi}_{\mu,M}:S_y(M)\longrightarrow[0,1],\qquad
 F^{\varphi}_{\mu,M}(\tp(b/M))=\mu(\varphi(x;b)).
\]
The measure is \emph{definable over $M$} if all these functions
are continuous. In particular, each is uniformly approximable by
finite real linear combinations of characteristic functions of
$M$-definable sets. 

If $\mathfrak C'\succeq\mathfrak C$ is a larger monster model,
$\mu|_{\mathfrak C'}$ denotes the canonical $M$-invariant extension
of an $M$-invariant global measure $\mu$: for a finite tuple
$b\in\mathfrak C'$, choose $b'\in\mathfrak C$ with $b'\equiv_M b$
and set
$(\mu|_{\mathfrak C'})(\varphi(x;b))=\mu(\varphi(x;b'))$.

If $\mu$ is definable over $M$ and $\nu$ is a global measure, the
Morley product is defined, for a formula $\varphi(x,y;c)$, by
\[
 (\mu_x\otimes\nu_y)(\varphi(x,y;c))
   =\int_{S_y(N)}\mu(\varphi(x,b;c))\,d(\nu|_N)(\tp(b/N)),
\]
where $N\succeq M$ contains $c$.
Set
\[
 \mu^{(1)}_{x_1}=\mu_{x_1},\qquad
 \mu^{(n+1)}_{x_1,\ldots,x_{n+1}}
   =\mu_{x_{n+1}}\otimes\mu^{(n)}_{x_1,\ldots,x_n}.
\]
The compatible union of these finite-coordinate measures is denoted
by $\mu^{(\omega)}$.
Morley products of definable measures are definable and associative
\cite[Proposition~2.6]{ConGann20};
we use the conventions and product facts of
\cite[Section~2]{InTheWild}.
For an $M$-definable map $f$, the pushforward is
$f_*\mu(X)=\mu(f^{-1}(X))$. Definable pushforwards in separate
coordinates commute with Morley products.

For a definable group $G$, we use the convolution
\[
 \mu*\nu=m_*(\mu_x\otimes\nu_y),\qquad m(x,y)=xy.
\]
Thus, for every definable $X\subseteq G$,
\begin{equation}\label{eq:convolution-definition}
 (\mu*\nu)(X)=\int\mu(Xb^{-1})\,d\nu(b).
\end{equation}
An integral in this form is always an integral over a Stone space
over a small model containing the relevant parameters. 
A definable homomorphism $f$ satisfies $f_*(\mu*\nu)=f_*\mu*f_*\nu$.

For $\bar a=(a_1,\ldots,a_n)$, define the average measure
\[
 \Av(\bar a)=\frac1n\sum_{i=1}^n\delta_{a_i},\qquad
 \Av(\bar a)(\varphi(x;b))
   =\frac{|\{i\leq n:\mathfrak C\models\varphi(a_i;b)\}|}{n}.
\]
Here $\delta_a$ is the Dirac measure of $\tp(a/\mathfrak C)$.

\begin{definition}\label{def:fam-fim}
$\mu\in\mathfrak M_x(\mathfrak C)$ is
\emph{finitely approximated over $M$} (\emph{fam over $M$}) if
for every formula $\varphi(x;y)$ and every $\varepsilon>0$ there
are $n\geq1$ and $\bar a\in(M^x)^n$ such that
\[
 \big|\Av(\bar a)(\varphi(x;b))-\mu(\varphi(x;b))\big|
       <\varepsilon\qquad\text{for every }b\in\mathfrak C^y.
\]
A measure $\mu$ definable over $M$ is a \emph{frequency interpretation
measure over $M$} (\emph{fim over $M$}) if for every
$\varphi(x;y)$ there are $M$-formulas
$\theta_n(x_1,\ldots,x_n)$ and real numbers $\varepsilon_n\to0$
such that
\[
 \mu^{(n)}(\theta_n)\longrightarrow1
\]
and, for every $n$, every $\bar a\models\theta_n$, and every $b$,
\[
 \big|\Av(\bar a)(\varphi(x;b))-\mu(\varphi(x;b))\big|
       \leq\varepsilon_n.
\]
We say that a measure is fam or fim if it has the indicated
property over some small model.
For an infinite tuple of variables, fim over $M$ means that every
finite-coordinate restriction is fim over $M$, as in
\cite[Definition~2.12]{GHK}.
\end{definition}

As usual, by Shelah's trick, finite approximation in fam/fim can be required for a finite list of formulas at once.
Every fim measure over a small model $M$ is fam over $M$, and
every fam measure over $M$ is definable over $M$ and finitely
satisfiable in $M$
\cite[Definition~4.1 and Proposition~4.3]{InTheWild}.
Fam measures are closed
under Morley products \cite[Proposition~4.10(a)]{InTheWild}; a fam measure
commutes with every definable measure \cite[Proposition~5.17]{InTheWild}.
In particular, $\mu^{(n)}$ is invariant under every permutation of
its coordinates when $\mu$ is fam. We will use this symmetry
explicitly when changing the order of integration.
Definable pushforwards preserve both approximation properties:
apply the corresponding definition to $\varphi(f(x);y)$, and in
the fim case take the definable image of $\theta_n$ under $f^n$.
Enlarging the base model preserves fam and fim.
The more recent product theorem for fim measures is
\cite[Theorem~1.3]{CGH26}.

\begin{lemma}\label{lem:fam-restriction}
Let $\mu\in\mathfrak{M}_x(\FC)$ be fam over $M$, and let $D$ be $M$-definable with $\mu(D)>0$. Then the normalized restriction
\[
 \mu_D(X):=\frac{\mu(X\cap D)}{\mu(D)}
\]
is fam over $M$.
\end{lemma}

\begin{proof}
Fix $\varphi(x;y)$ and $\varepsilon>0$. 
Set $t:=\mu(D)$ and choose
$0<\delta<\min\{t/2,\varepsilon t/4\}$ and a tuple $\bar a$
which approximates $D(x)$ and all instances of
$D(x)\wedge\varphi(x;y)$ within $\delta$.
Put $r=\Av(\bar a)(D)$, and let $\bar a_D$ be the tuple obtained
by retaining precisely the entries in $D$. Since $r>t-\delta>0$,
this tuple is nonempty. For every $b$,
\begin{IEEEeqnarray*}{rCl}
  \big|\Av(\bar a_D)(\varphi(x;b))-\mu_D(\varphi(x;b))\big| & = & \left|\frac{\Av(\bar a)(D\wedge\varphi(x;b))}{r}
                -\frac{\mu(D\wedge\varphi(x;b))}{t}\right| \\
        & \leq& \frac{\delta}{r}
       +\frac{\mu(D\wedge\varphi(x;b))|t-r|}{rt}
 \leq\frac{2\delta}{t-\delta}<\varepsilon.
\end{IEEEeqnarray*}
Thus $\bar a_D$ witnesses the required approximation.
\end{proof}

An analogous preservation property under restriction holds for fim measures:

\begin{lemma}\label{lem:positive-conditioning}
Let $\mu\in\mathfrak{M}_x(\FC)$ be fim over $M$, and let $D$ be an
$M$-definable set with $\mu(D)>0$. Then the measure
\[
 \nu(X):=\frac{\mu(X\cap D)}{\mu(D)}
\]
is fim over $M$.
\end{lemma}

\begin{proof}
Put $t=\mu(D)$. If $t=1$, then $\nu=\mu$, so assume $0<t<1$.
The measure $\nu$ is definable over $M$, directly from its
definition. 

Fix a formula $\varphi(x;y)$. Choose $M$-formulas
$\theta_m(x_1,\ldots,x_m)$ witnessing fim simultaneously for
$D(x)$ and $D(x)\wedge\varphi(x;y)$.
Thus $\mu^{(m)}(\theta_m)\to1$, and there are numbers
$\varepsilon_m\to0$ such that, for every
$\bar a\models\theta_m$ and every $b$,
$$
\begin{aligned}
|\Av(\bar a)(D)-t|&\leq\varepsilon_m,\\
|\Av(\bar a)(D\wedge\varphi(x;b))-t\nu(\varphi(x;b))|
&\leq\varepsilon_m.
\end{aligned}
$$

For $n\geq1$, put $k_n=\lceil n/t\rceil$, write
$\bar x=(x_1,\ldots,x_{k_n})$ and $\bar z=(z_1,\ldots,z_n)$,
and consider
$$\lambda_n=\nu_{\bar z}^{(n)}\otimes\mu_{\bar x}^{(k_n)}.$$
Define an $M$-definable map
$$s_n:(\mathfrak C^x)^{k_n}\times D^n\longrightarrow D^n$$
as follows. Let $\bar a=(a_1,\ldots,a_{k_n})$ belong to
$(\mathfrak C^x)^{k_n}$ and let $\bar d=(d_1,\ldots,d_n)\in D^n$.
Write $\{i\leq k_n:a_i\in D\}=\{i_1,\ldots,i_r:i_1<\cdots<i_r\}$.
Set
$$
s_n(\bar a,\bar d)=
\begin{cases}
(a_{i_1},\ldots,a_{i_n}),&r\geq n,\\
(a_{i_1},\ldots,a_{i_r},d_1,\ldots,d_{n-r}),&r<n.
\end{cases}
$$
Every entry of the resulting tuple lies in $D$.
For each fixed $I\subseteq\{1,\ldots,k_n\}$, the condition
$\{i:a_i\in D\}=I$ is $M$-definable, and on the corresponding
part of the domain $s_n$ is a fixed coordinate projection.
Hence $s_n$ is $M$-definable.
The domain of $s_n$ has $\lambda_n$-measure one.

\begin{clm}
    $(s_n)_*\lambda_n=\nu^{(n)}$.
\end{clm}

\begin{clmproof}
For each $I\subseteq\{1,\ldots,k_n\}$, put
$$E_I(\bar x)=\bigwedge_{i\in I}D(x_i)\wedge
\bigwedge_{i\notin I}\neg D(x_i).$$
Let $X\subseteq D^n$ be definable.
Since the formulas $E_I$ partition the space of $\bar x$-tuples,
$$
\begin{aligned}
((s_n)_*\lambda_n)(X)
&=\lambda_n(s_n^{-1}[X])\\
&=\sum_{I\subseteq\{1,\ldots,k_n\}}
  \lambda_n(s_n^{-1}[X]\cap E_I).
\end{aligned}
$$
Fix $I=\{i_1,\ldots, i_r\}$ with $i_1<\cdots<i_r$.
If $r\geq n$, then
$$s_n^{-1}[X]\cap E_I
=\{(\bar a,\bar d)\in\operatorname{dom}(s_n):
\bar a\models E_I,\ (a_{i_1},\ldots,a_{i_n})\in X\}.$$
The condition of belonging to $X$ involves only the indicated
$n$ coordinates of $\bar a$.
Integration in each of the other $r-n$ coordinates restricted
to $D$ contributes $t$, and integration in each of the
$k_n-r$ coordinates restricted to $\neg D$ contributes $1-t$.
All $z$-coordinates are unrestricted within $D$ and have measure
$\nu$, so their contribution is one.
In the remaining $n$ coordinates, the identity
$\mu(\,\cdot\,\cap D)=t\nu$ gives
$$\lambda_n(s_n^{-1}[X]\cap E_I)
=t^{r-n}(1-t)^{k_n-r}t^n\nu^{(n)}(X)
=t^r(1-t)^{k_n-r}\nu^{(n)}(X).$$

If $r<n$, then
$$s_n^{-1}[X]\cap E_I
=\{(\bar a,\bar d)\in\operatorname{dom}(s_n):
\bar a\models E_I,\
(a_{i_1},\ldots,a_{i_r},d_1,\ldots,d_{n-r})\in X\}.$$
Here integration in the $k_n-r$ unselected $x$-coordinates
contributes $(1-t)^{k_n-r}$, and the unused $z$-coordinates
contribute one.
Restriction to $D$ in each of the $r$ selected $x$-coordinates
replaces $\mu=t\nu + \mu(\ldots\cap\neg D)$ by $t\nu$, while the selected $z$-coordinates
already have measure $\nu$.
The selected coordinates occur in their original order, so
the definition of the Morley product gives
$$\lambda_n(s_n^{-1}[X]\cap E_I)
=t^r(1-t)^{k_n-r}\nu^{(n)}(X).$$
Thus, in both cases,
$$\lambda_n(s_n^{-1}[X]\cap E_I)
=t^{|I|}(1-t)^{k_n-|I|}\nu^{(n)}(X).$$
Substituting into the above sum, we obtain
\[
\begin{aligned}
((s_n)_*\lambda_n)(X)
&=\sum_{I\subseteq\{1,\ldots,k_n\}}
t^{|I|}(1-t)^{k_n-|I|}\nu^{(n)}(X)\\
&=(t+(1-t))^{k_n}\nu^{(n)}(X)
=\nu^{(n)}(X).
\end{aligned}\]
\end{clmproof}

Let $\psi_n$ define the image
$s_n(\theta_{k_n}\times D^n)$, which is $M$-definable.
Then
$$\nu^{(n)}(\psi_n)=\lambda_n(s_n^{-1}(\psi_n))\geq\lambda_n(\theta_{k_n}\times D^n)
=\mu^{(k_n)}(\theta_{k_n})\longrightarrow1.$$
It remains to verify uniform approximation.
Let $\bar c\models\psi_n$, and choose
$\bar a\models\theta_{k_n}$ and $\bar d\in D^n$
with $s_n(\bar a,\bar d)=\bar c$.
Write $k=k_n$ and let $r$ be the number of coordinates of
$\bar a$ lying in $D$.
For every $b\in\FC^y$, we have
$$
\begin{aligned}
&|\Av(\bar c)(\varphi(x;b))-\nu(\varphi(x;b))|\\
&\quad \leq
\left|\Av(\bar c)(\varphi(x;b))
-\frac{k}{n}\Av(\bar a)(D(x)\wedge\varphi(x;b))\right|\\
&\qquad\quad
+\frac{k}{n}\left|\Av(\bar a)(D(x)\wedge\varphi(x;b))
-t\nu(\varphi(x;b))\right|
+\frac{|kt-n|}{n}\nu(\varphi(x;b))\\
&\quad\overset{\mathrm{(A)}}{\leq}
\frac{|r-n|}{n}+\frac{k}{n}\varepsilon_k+\frac{t}{n}\\
&\quad\leq
\frac{|r-kt|}{n}+\frac{|kt-n|}{n}
+\frac{k}{n}\varepsilon_k+\frac{t}{n}\\
&\quad\overset{\mathrm{(B)}}{\leq}
\frac{2k}{n}\varepsilon_k+\frac{2t}{n}\\
&\quad=\frac{2k_n}{n}\varepsilon_{k_n}+\frac{2t}{n}
\longrightarrow0.
\end{aligned}
$$
The inequalities are justified as follows:
\begin{itemize}

\item[(A)]
Inequality follows from three observations:
\begin{enumerate}[(i)]
    \item 
    $k\Av(\bar a)(D(x)\wedge\varphi(x;b))$ counts
the coordinates of $\bar a$ lying in $D$ and satisfying
$\varphi(x;b)$, whereas $n\Av(\bar c)(\varphi(x;b))$
counts the coordinates of $\bar c$ satisfying $\varphi(x;b)$.
To obtain $\bar c$, the map $s_n$ either discards $r-n$
of the coordinates of $\bar a$ lying in $D$, or retains
all of them and appends $n-r$ coordinates.
Thus these two counts differ by at most $|r-n|$,

\item the fim approximation for $D(x)\wedge\varphi(x;b)$
bounds the second term by $k\varepsilon_k/n$,

\item 
$0\leq kt-n<t$ and $\nu(\varphi(x;b))\leq1$
bound the last term by $t/n$.
\end{enumerate}

\item[(B)]
Inequality follows from the fim approximation for $D$,
which gives $|r-kt|\leq k\varepsilon_k$, together with
$|kt-n|<t$.
\end{itemize}

The convergence follows from $\varepsilon_{k_n}\to0$
and $k_n/n=\lceil n/t\rceil/n\to1/t$.
The bound is uniform in $b$ and in every realization
$\bar c$ of $\psi_n$.
\end{proof}

For $\mu\in\mathfrak{M}_G(\FC)$, write
$$\Stabr(\mu)=\{g\in G(\C):\mu*\delta_g=\mu\}.$$
For an idempotent fim measure $\mu$, \emph{generic transitivity} means
concentration on $\Stabr(\mu)$. Equivalently, the map
$(a,b)\mapsto(ab,b)$ preserves $\mu^{(2)}$
\cite[Proposition~3.37]{CGK}. The right stabilizer is type-definable
over any model over which $\mu$ is definable
\cite[Fact~3.35]{CGK}. If $\mu$ is generically transitive, it is the
unique left-invariant and the unique right-invariant global measure
concentrating on that stabilizer, and the left and right stabilizers
coincide \cite[Remark~3.39]{CGK}.
Thus, generic transitivity of $\mu$ yields the conclusion of the
Idempotent Measure Conjecture for $\mu$
\cite[Conjecture~1.3]{GHK}; see also \cite[Problem~3.41]{CGK}.

\section{Cosets and centralizers of positive measure}

Throughout this section, $G$ is a definable group (in particular $G$ is a definable subset of $\FC$ and $G(M)$ denotes $G\cap M$). 
The centralizer of
a subset $D\subseteq G$ is $C_G(D)=\{g\in G:(\forall d\in D)\ gd=dg\}$.
If $D$ is definable, then so is $C_G(D)$.

\begin{lemma}\label{lem:cosets}
Let $\mu\in\mathfrak{M}_G(\FC)$ be idempotent and definable, and let $H\leq G$ be definable. 
If some right
$H$-coset has positive measure, there is a definable subgroup
$L\leq G$ such that
\[
 \mu(L)=1,\qquad [L:L\cap H]=r<\infty,\qquad \mu(H)=\frac1r.
\]
There are exactly $r$ right $H$-cosets of positive measure, and each
has measure $1/r$. In particular, whether or not a positive-measure
coset exists, $\mu(Ha)\leq\mu(H)$ for every $a\in G$.
\end{lemma}
\begin{proof}
For every $t>0$, there are at most $\lfloor 1/t\rfloor$ distinct
right $H$-cosets of measure at least $t$: any finite collection of
such cosets is disjoint, and its union has measure at most one.
Choose a coset of measure $t_0>0$. The largest measure among the
finitely many cosets of measure at least $t_0$ is therefore the
largest measure among all right $H$-cosets. Denote it by $m$, and
write
\[
 \mathcal A=\{Ha:a\in G,\ \mu(Ha)=m\}
             =\{C_1,\ldots,C_r\}.
\]
For $1\leq i\leq r$, let $E_i=\{b\in G:C_i b^{-1}\in\mathcal A\}$.
This is a definable set. Indeed, if $C_i=Ha_i$, then
\[
 b\in E_i\quad\Longleftrightarrow\quad
 \bigvee_{j=1}^{r} a_i b^{-1}a_j^{-1}\in H.
\]
Choose a small model $M$ containing the parameters of $H$ and all
$a_j$, and over which $\mu$ is definable. For each $i$, the function
\[
 f_i:S_G(M)\longrightarrow[0,m],\qquad
 f_i(\tp(b/M))=\mu(C_i b^{-1})
\]
is well-defined and continuous. By the definitions of $\mathcal A$
and $E_i$, the clopen set defined by $E_i$ is exactly
$\{q\in S_G(M):f_i(q)=m\}$. Formula \ref{eq:convolution-definition} and idempotence give
\[
 \int_{S_G(M)}(m-f_i)\dd\mu
 =m-(\mu*\mu)(C_i)=m-\mu(C_i)=0.
\]
By continuity $m-f_i=0$ on $\supp(\mu|_M)$.
Thus $f_i=m$ almost everywhere, and $\mu(E_i)=1$.

Consider the setwise stabilizer of the finite set of cosets
$\mathcal A$ under right translation:
\[
 L=\{b\in G:\mathcal A b=\mathcal A\}=\bigcap_{i=1}^{r}E_i\leq G.
\]
Consequently $L$ is definable and $\mu(L)=1$.

Since $\mu(C_1)>0$ and $\mu(L)=1$, choose $b\in C_1\cap L$.
Then $C_1b^{-1}=H$, so $H\in\mathcal A$. If $D$ is any right
$H$-coset with $\mu(D)>0$, choose $a\in D\cap L$. It follows
that $D=Ha\in\mathcal A$. Hence $\mathcal A$ consists of all
the cosets of positive measure. Also $L\subseteq\bigcup\mathcal A$,
because $H\in\mathcal A$ and $\mathcal A L=\mathcal A$. Finite
additivity now gives
\[
 1=\mu\Bigl(\bigcup\mathcal A\Bigr)=rm.
\]
For each $C_i$, choose $b_i\in C_i\cap L$. Then
$C_i\cap L=(H\cap L)b_i$. These intersections partition $L$,
so $[L:H\cap L]=r$. Finally, if all right $H$-cosets have measure
zero, the last assertion of the lemma follows directly.
\end{proof}

Taking finite $G$ and $H=\{1\}$ in Lemma~\ref{lem:cosets} recovers the following
finite-group fact: an idempotent probability on a finite group is
the counting probability on a subgroup. 
This is the finite case of the classical compact-group theorem of Kawada--It\^o~\cite{kawada1940probability} and Wendel~\cite{Wendel}; see also Pym's locally compact group extension~\cite[\S A, Theorem~4.1]{Pym62}.

\begin{lemma}\label{lem:intersect}
Let $\mu\in\mathfrak{M}_G(\FC)$ be idempotent and definable.
For definable subgroups $H_1,\ldots,H_t\leq G$,
\[
 \mu\big(\bigcap_{i=1}^{t}H_i\big)
       \geq\prod_{i=1}^{t}\mu(H_i).
\]
If $H_1,H_2\leq G$ are definable and
$\mu(H_1),\mu(H_2)\geq\epsilon>0$, then $\mu(H_1\triangle H_2)=0$
or $\mu(H_1\triangle H_2)\geq\epsilon/2$.
\end{lemma}

\begin{proof}
For the first assertion we may assume that every $\mu(H_i)$ is
positive. Lemma~\ref{lem:cosets} provides definable subgroups
$L_i\leq G$ with $\mu(L_i)=1$ and
$[L_i:L_i\cap H_i]<\infty$. Set $L=\bigcap_iL_i$ and
$A_i=L\cap H_i$. Then $\mu(L)=1$ and $[L:A_i]<\infty$.
The subgroup
\[
 N=\bigcap_{i=1}^{t}\bigcap_{\ell\in L}\ell A_i\ell^{-1}
\]
is definable, normal, and of finite index in $L$. Definability holds
because each $A_i$ has only finitely many conjugates in $L$.
Regard $\mu$ as a measure on $L$, and push it forward to $L/N$.
The resulting idempotent measure is 
the normalized counting measure
on a subgroup $F\leq L/N$ (by \cite[\S A, Theorem 4.1]{Pym62}). 
If $V_i=F\cap(A_i/N)=F\cap\;(L\cap H_i)/N$, then
\[
 \mu(H_i)=\frac{|V_i|}{|F|},\qquad
 \mu\big(\bigcap_iH_i\big)=\frac{|\bigcap_iV_i|}{|F|}.
\]
For subgroups $F_1,F_2\leq F$, the set $F_1F_2$ has cardinality
$|F_1||F_2|/|F_1 \cap F_2|\leq |F|$. 
Thus $|F_1\cap F_2|/|F|\geq(|F_1|/|F|)(|F_2|/|F|)$.
Iterating this inequality proves the first assertion.

For the second assertion, use the same finite quotient for $H_1$ and
$H_2$, and let $F_1,F_2\leq F$ be their respective images intersected
with $F$. Then
$\mu(H_1\triangle H_2)=|F_1\triangle F_2|/|F|$. If this is positive,
either $F_1\cap F_2$ is a proper subgroup of $F_1$ or it is a proper
subgroup of $F_2$. In the first case,
\[
 \mu(H_1\triangle H_2)\geq\frac{|F_1\setminus F_2|}{|F|}
 \geq\frac{|F_1|}{2|F|}=\frac{\mu(H_1)}2\geq\frac\epsilon2;
\]
the second case is identical with $H_1$ and $H_2$ interchanged.
\end{proof}

\begin{lemma}\label{lem:full}
Let $\mu\in\mathfrak{M}_G(\FC)$ be fam, 
and let
$D\subseteq G$ be definable. If $\mu(C_G(d))=1$ for every
$d\in D$, then $\mu(C_G(D))=1$.
\end{lemma}

\begin{proof}
Put $\Gamma=\langle D\rangle$. Every element $d\in\Gamma$ is a
word in finitely many elements $d_1,\ldots,d_k$ of $D$ and their
inverses. Since $\bigcap_{j=1}^{k}C_G(d_j)\subseteq C_G(d)$,
we obtain $\mu(C_G(d))=1$ for every $d\in\Gamma$.

Suppose, towards a contradiction, that
$\delta=\mu(G\setminus C_G(D))>0$, and choose
$0<\epsilon<\delta/4$. Finite approximation gives
$x_1,\ldots,x_n\in G$ such that
\[
 \left|\frac{|\{i:x_i\in G\setminus C_G(D)\}|}{n}
                  -\delta\right|<\epsilon
\]
and, simultaneously, for every $g\in G$,
\[
 \left|\frac{|\{i:x_ig=gx_i\}|}{n}
                  -\mu(C_G(g))\right|<\epsilon.
\]
Let $I=\{i: x_i\in G\setminus C_G(D)\}$. The first approximation inequality
gives $\frac{|I|}{n}>\delta-\epsilon>0$.
For $\gamma\in\Gamma$, put
$$q(\gamma):=\frac{|\{i:x_i \gamma\ne \gamma x_i\}|}{n}=
1-\frac{|\{i:x_i \gamma=\gamma x_i\}|}{n}<\epsilon,$$
the equality and inequality here follow by $\mu(C_G(\gamma))=1$
and by the second approximation inequality above.

For every $i\in I$, there is some $d_i\in D$ such that
$x_i d_i\ne d_i x_i$. As $d_i\in\Gamma$, the subgroup
$C_\Gamma(x_i):=\{a\in\Gamma:ax_i=x_i a\}=\Gamma\cap C_G(x_i)$
is proper in $\Gamma$. 
Now, apply Lemma~\ref{lem:avoid} to the finite
family $(C_\Gamma(x_i))_{i\in I}$, with tolerance $1/6$.
We obtain a finitely supported probability $\nu$ on $\Gamma$
such that
$$\nu(C_\Gamma(x_i))\leq\frac12+\frac16=\frac23$$
for $i\in I$.
Consequently, for each $i\in I$
$$\nu(\{\gamma\in\Gamma:x_i \gamma \ne \gamma x_i\})
=1-\nu(C_\Gamma(x_i))\geq\frac13.$$

Expanding the definition of $q$ and interchanging two finite sums, we obtain
$$
\begin{aligned}
\sum_{\gamma\in\supp(\nu)}\nu(\gamma)q(\gamma)
&=\frac1n\sum_{\gamma\in\supp(\nu)}\nu(\gamma)
  |\{i:x_i\gamma\ne\gamma x_i\}|\\
&=\frac1n\sum_{i=1}^{n}
  \sum_{\substack{\gamma\in\supp(\nu)\\
                  x_i\gamma\ne\gamma x_i}}\nu(\gamma)\\
&=\frac1n\sum_{i=1}^{n}
 \nu(\{\gamma\in\Gamma:x_i \gamma \ne \gamma x_i\}) \\
&\geq\frac{|I|}{3n}
>\frac{\delta-\epsilon}{3}
>\epsilon,
\end{aligned}
$$
where the last inequality follows from $\epsilon<\delta/4$.

On the other hand, $q(\gamma)<\epsilon$ for every $\gamma\in \supp(\nu)$,
thus $\sum_{\gamma\in \supp(\nu)}\nu(\gamma)q(\gamma) <\epsilon$,
a contradiction. Therefore $\mu(C_G(D))=1$.
\end{proof}

\begin{lemma}
\label{lem:positive}
Let $\mu\in\mathfrak{M}_G(\FC)$
be fam and idempotent,  and let
$D\subseteq G$ be definable. If there is $\epsilon>0$ such that
$\mu(C_G(d))\geq\epsilon$ for every $d\in D$, then
$\mu(C_G(D))>0$.
\end{lemma}

\begin{proof}
The assertion is immediate if $D=\emptyset$, so assume that
$D\ne\emptyset$. Apply finite approximation to the formula
defining $C_G(y)\triangle C_G(z)$. We obtain
$x_1,\ldots,x_n\in G$ such that for all $a,b\in G$,
\[
 \left|\frac{|\{i:x_i\in C_G(a)\triangle C_G(b)\}|}{n}
       -\mu(C_G(a)\triangle C_G(b))\right|<\epsilon/4.
\]
If $a,b\in D$ satisfy
\[
 \{i:x_i\in C_G(a)\}=\{i:x_i\in C_G(b)\},
\]
then $\mu(C_G(a)\triangle C_G(b))<\epsilon/4$. By
Lemma~\ref{lem:intersect}, this measure must be zero. There are $2^n$ subsets of $\{1,\ldots,n\}$, so the equivalence relation
\[
 a\sim b\quad\Longleftrightarrow\quad
 \mu(C_G(a)\triangle C_G(b))=0
\]
has finitely many classes on $D$. Choose one element
$a_1,\ldots,a_t$ from each class and put
$H=\bigcap_{j=1}^{t}C_G(a_j)$. The first assertion of
Lemma~\ref{lem:intersect} gives $\mu(H)\geq\epsilon^t>0$.

By Lemma~\ref{lem:fam-restriction}, the measure
\[
 \nu(X)=\frac{\mu(X\cap H)}{\mu(H)}
\]
is fam over a small model containing the parameters of $H$ and 
the model over which $\mu$ is fam.

For each $d\in D$, some $a_j$ satisfies
$\mu(C_G(d)\triangle C_G(a_j))=0$. Since $H\subseteq C_G(a_j)$,
we have $\nu(C_G(d))=1$. 
Lemma~\ref{lem:full} yields $\nu(C_G(D))=1$, and hence 
$\mu(C_G(D))\geq\mu(H)>0$.
\end{proof}

\section{Proof of the main theorem}
\label{sec:commutator}

The proof uses the centralizer-and-quotient induction appearing in
Palac\'in~\cite[Theorem~2.9]{Palacin}. 
First, let us recall the theorem:

\begin{maintheorem}
Let $\mu\in\mathfrak{M}_G(\FC)$ be fam and idempotent, and let $k\in\mathbb{N}$.
Then, the following are equivalent:
\begin{enumerate}
\item $d_k(\mu)>0$;
\item there are definable subgroups $K\trianglelefteq R\leq G$ such that
\[
 \mu(R)=1,\qquad [R:K]<\infty,\qquad
 K\text{ is nilpotent of class at most }k.
\]
\end{enumerate}
\end{maintheorem}

\begin{proof}
We first prove that $d_k(\mu)>0$ implies the existence of $K$ and
$R$ as in the statement, by induction on $k$.
For $k=0$, the hypothesis is $\mu(\{1\})>0$.
Lemma~\ref{lem:cosets}, applied to $H=\{1\}$, gives a finite
definable subgroup $R$ of measure one; take $K=\{1\}$.

Suppose $k\geq1$ and that the assertion holds with $k-1$.
Choose a small model $M$ containing the parameters defining $G$
and over which $\mu$ is fam. Then $\mu$ and $\mu^{(k)}$
are definable over $M$
\cite[Fact~2.2(b) and Proposition~2.6]{ConGann20}.
Write $\bar x=(x_1,\ldots,x_k)$ and put
$$\eta=(w_k)_*(\mu^{(k)}).$$
Since $w_k:G^k\to G$ is $M$-definable, $\eta$ is definable
over $M$.
Define
$$f:S_G(M)\longrightarrow[0,1],\qquad f(\tp(a/M))=\mu(C_G(a))=\mu([a,x]=1).$$
This function is well-defined and continuous.
The map $w_k$ induces a continuous map
$$w_{k,M}:S_{G^k}(M)\longrightarrow S_G(M),\qquad
w_{k,M}(\tp(\bar a/M))=\tp(w_k(\bar a)/M).$$
By the definition of $\eta$, the corresponding regular Borel
measures satisfy
$$\eta|_M=(w_{k,M})_*(\mu^{(k)}|_M).$$
Since $w_{k+1}(\bar x,x_{k+1})=[w_k(\bar x),x_{k+1}]$,
we have
\begin{equation}\label{eq:integral}
\begin{aligned}
0<d_k(\mu)
&=\mu^{(k+1)}(w_{k+1}=1)\\
&=(\mu_{x_{k+1}}\otimes\mu^{(k)}_{\bar x})([w_k(\bar x),x_{k+1}]=1)\\
&=\int_{\bar{p}\in S_{G^k}(M)} f(w_{k,M}(\bar{p}))\,\dd(\mu^{(k)}|_M)(\bar{p})\\
&=\int_{S_G(M)} f(q)\,\dd(\eta|_M)(q).
\end{aligned}
\end{equation}
Since the above integral against $\eta$
is positive, for some $\epsilon>0$ the open set
$O=\{q\in S_G(M) :f(q)>\epsilon\}$ has positive $\eta$-measure.
By regularity, there is a clopen set of positive measure contained in $O$. Let $D\subseteq G$ be the corresponding $M$-definable set. Thus
\[
 \eta(D)>0,\qquad \mu(C_G(d))>\epsilon\quad(d\in D).
\]
By Lemma~\ref{lem:positive}, $H=C_G(D)$ satisfies $\mu(H)>0$.
Applying Lemma~\ref{lem:cosets} to $H$, choose a definable subgroup
$L\leq G$ such that
\[
 \mu(L)=1,\qquad [L:L\cap H]<\infty.
\]
Let
\[
 N=\bigcap_{\ell\in L}\ell(L\cap H)\ell^{-1},
 \qquad C=C_L(N).
\]
The subgroup $N$ is definable, normal, and of finite index in $L$;
the intersection defining it has only finitely many distinct terms.
The group $C$ is definable and normal in $L$.

Since $\mu(L)=1$, the product $\mu^{(k)}$ assigns measure one to
$L^k$, so $\eta(L)=1$. Every element of $D$ commutes with every
element of $H$, and therefore with every element of $N\subseteq H$.
Consequently
\[
 D\cap L\subseteq C,
 \qquad \eta(C)\geq\eta(D\cap L)=\eta(D)>0.
\]
Let $\pi:L\to Q=L/C$ be the definable quotient homomorphism,
and put $\nu=\pi_*\mu$. Then $\nu$ is fam (by Lemma \ref{lem:fam-restriction} and definability of $\pi$) and idempotent. 
Since homomorphisms preserve commutators,
\[
 d_{k-1}(\nu)
 =\nu^{(k)}(w_k=1)
 =\mu^{(k)}(w_k\in C)=\eta(C)>0.
\]
The induction hypothesis gives definable subgroups
$K_Q\trianglelefteq R_Q\leq Q$ with
\[
 \nu(R_Q)=1,\qquad [R_Q:K_Q]<\infty,
 \qquad K_Q\text{ nilpotent of class at most }k-1.
\]
Define
\[
 R=\pi^{-1}(R_Q),\qquad K=N\cap\pi^{-1}(K_Q).
\]
These groups are definable, $\mu(R)=1$, and $K\trianglelefteq R$.
Moreover,
\[
 [R:K]\leq[L:N]\,[R_Q: K_Q]<\infty.
\]
The image $\pi(K)$ is a subgroup of $K_Q$, and
$\ker(\pi|_K) = K\cap C\subseteq Z(K)$, because
$K\subseteq N$ and $C=C_L(N)$. 
Thus $K$ is a central extension of a group of nilpotency class at most $k-1$, and has class at most $k$.

Conversely, suppose $K\trianglelefteq R\leq G$ satisfy the
conditions in the theorem. The pushforward of $\mu$ to the finite
group $R/K$ is an idempotent measure, hence is 
the normalized counting measure on a
subgroup $F\leq R/K$ (by \cite[\S A, Theorem 4.1]{Pym62}). Its value at the identity gives
$\mu(K)=1/|F|>0$. Since $K$ has nilpotency class at most $k$,
$w_{k+1}$ is identically one on $K^{k+1}$. Therefore
$d_k(\mu)\geq\mu^{(k+1)}(K^{k+1})$. 
By the definition of the Morley product
\cite[Definition~3.2 and Proposition~3.5(1)]{Artem_Kyle},
its value on a definable rectangle is the product of the
measures of its factors. Applying this repeatedly gives
$\mu^{(k)}(K^k)=\mu(K)^k$. Thus,
\[d_k(\mu)\geq\mu^{(k+1)}(K^{k+1})=\mu(K)^{k+1}>0.\qedhere\]
\end{proof}

\section{Generic transitivity under finite extensions}
In Corollary \ref{cor:gt}, we present an application of Theorem \ref{thm:main}
in proving generic transitivity of idempotent fim measures on some class of definable groups,
and hence in proving the Idempotent Measure Conjecture (cf. \cite{CGK}, \cite{GHK}).
Corollary \ref{cor:gt} follows also 
from the results of \cite{HoffmannSOLVABLE},
but here we give a slightly different strategy for its proof, which uses transfer of generic transitivity over finite extensions (Theorem \ref{thm:finite-extension}), where \cite{HoffmannSOLVABLE} uses 
transfer of generic transitivity over finite kernels.

\begin{theorem}[Finite-extension transfer]\label{thm:finite-extension}
Let $N\trianglelefteq G$ be a definable subgroup of finite index.
Suppose that every global fim idempotent measure concentrated on
$N$ is generically transitive. Then every global fim idempotent
measure on $G$ is generically transitive.
\end{theorem}

\begin{proof}
Let $\mu\in\mathfrak{M}_G(\FC)$ be fim and idempotent, 
and let
$\pi:G\to G/N$ be the quotient map. 
Choose a small model $M$ over which $G,N$ are defined and
$\mu$ is fim, containing every element of $G/N$.

The pushforward $\pi_*\mu$ is idempotent, hence is the normalized
counting measure on a subgroup $F\leq G/N$
\cite[\S~A, Theorem~4.1]{Pym62}.
Put $n=|F|$ and, for each $f\in F$, define
$$D_f=\pi^{-1}(f),\qquad \nu_f(X)=n\mu(X\cap D_f).$$
Each $\nu_f$ is definable over $M$, and
$$\mu=\frac1n\sum_{f\in F}\nu_f.$$

Since $\pi_*\mu$ is generically transitive,
\cite[Lemma~3.2]{HoffmannSOLVABLE} gives
$$((x,y)\mapsto(xy,\pi(y)))_*(\mu^{(2)})=\mu\otimes\pi_*\mu.$$
For a definable $X\subseteq G$ and $f\in F$, evaluating
the preceding identity on $X\times\{f\}$ gives
\begin{IEEEeqnarray*}{rCl}
    \frac1n(\mu*\nu_f)(X) &=& \frac1n\int_G\mu(Xy^{-1})\,d\nu_f(y)=\int_{D_f}\mu(Xy^{-1})\,d\mu(y)\\
&=& \mu^{(2)}(xy\in X\wedge\pi(y)=f)=(\mu\otimes\pi_*\mu)(X\times\{f\})\\
&=&\mu(X)(\pi_*\mu)(\{f\})=\frac1n\mu(X).
\end{IEEEeqnarray*}
The third equality uses the definition of the Morley product
and symmetry of $\mu^{(2)}$,
i.e. $\mu_x\otimes\mu_y=\mu_y\otimes\mu_x$
(\cite[Theorem~5.16(a)]{InTheWild}).
The fourth equality is the preceding pushforward identity,
since the inverse image of $X\times\{f\}$ is defined by
$xy\in X\wedge\pi(y)=f$.

Thus, $\mu*\nu_f=\mu$ for every $f\in F$.
Now, fix $f,g\in F$ and a definable set $X\subseteq G$.
For every $f'\in F$, the measure $\nu_{f'}\otimes\nu_g$
concentrates on $D_{f'}\times D_g$.
Since $\pi$ is a homomorphism, multiplication maps this set
into $D_{f'g}$, so $\nu_{f'}*\nu_g$ concentrates on $D_{f'g}$.
The fibres $D_{f'g}$ and $D_{fg}$ are disjoint whenever
$f'\ne f$. Consequently,
$$
(\nu_{f'}*\nu_g)(X\cap D_{fg})=
\begin{cases}
(\nu_f*\nu_g)(X),&f'=f,\\
0,&f'\ne f.
\end{cases}
$$
Using $\mu=\frac1n\sum_{f'\in F}\nu_{f'}$, linearity of
convolution, and $\mu*\nu_g=\mu$, we obtain
$$
\begin{aligned}
\frac1n(\nu_f*\nu_g)(X)
&=\frac1n\sum_{f'\in F}(\nu_{f'}*\nu_g)(X\cap D_{fg})\\
&=(\mu*\nu_g)(X\cap D_{fg})\\
&=\mu(X\cap D_{fg})\\
&=\frac1n\nu_{fg}(X).
\end{aligned}
$$
Since $X$ was arbitrary, this proves
$\nu_f*\nu_g=\nu_{fg}$ for every $f,g\in F$.

Let $e$ be the identity of $F$ and put $\lambda=\nu_e$.
Then $\lambda\ast\lambda=\lambda$, 
and Lemma~\ref{lem:positive-conditioning}
shows that $\lambda$ is fim over $M$.
Since $\lambda$ concentrates on $N$, the hypothesis implies that
it concentrates on the $M$-type-definable subgroup $H=\Stabr(\lambda)\leq N$.

Since $\Stabr(\mu)$ is $M$-type-definable and
$\supp(\mu|_M)$ has measure one, it suffices to prove that
$\mu*\delta_b=\mu$ whenever
$\tp(b/M)\in\supp(\mu|_M)$.
Take $b\in G$ with $\tp(b/M)\in\supp(\mu|_M)$.
We have that $\pi^{-1}(F)$ is $M$-definable and has measure one.
Suppose that $\pi(b)\not\in F$, then the formula $\pi(x)\not\in F$ belongs to $\tp(b/M)$, however it has measure zero, a contradiction. 
Thus $f:=\pi(b)\in F.$
Moreover, $\tp(b/M)\in\supp(\nu_f|_M)$:
for every $M$-definable set $Y$ containing $b$, the set
$Y\cap D_f$ is $M$-definable and contains $b$, so
$\nu_f(Y)=n\mu(Y\cap D_f)>0$.

For every $M$-definable $X\supseteq H$, the continuous function
$$S_G(M)\longrightarrow[0,1],\qquad
\tp(g/M)\longmapsto\nu_{f^{-1}}(Xg^{-1})$$
has $\nu_f|_M$-integral $(\nu_{f^{-1}}*\nu_f)(X)=\lambda(X)=1$.
It therefore equals one on $\supp(\nu_f|_M)$.
In particular,
$$(\nu_{f^{-1}}*\delta_b)(X)=\nu_{f^{-1}}(Xb^{-1})=1.$$
Hence, $(\nu_{f^{-1}}\ast\delta_b)(H)=1$.
By the definition of $H$, for every definable $X\subseteq G$
we have $\lambda(Xh^{-1})=\lambda(X)$ whenever $h\in H$.
We compute
\[
\begin{aligned}
\bigl(\lambda*(\nu_{f^{-1}}*\delta_b)\bigr)(X)
&=\int_G\lambda(Xa^{-1})\,d(\nu_{f^{-1}}*\delta_b)(a)\\
&=\int_H\lambda(Xa^{-1})\,d(\nu_{f^{-1}}*\delta_b)(a)\\
&=\int_H\lambda(X)\,d(\nu_{f^{-1}}*\delta_b)(a)=\lambda(X).
\end{aligned}
\]
Using the identities
$\mu*\nu_{f^{-1}}=\mu$ and $\mu*\lambda=\mu$, we conclude that
$$
\begin{aligned}
\mu*\delta_b
&=(\mu*\nu_{f^{-1}})*\delta_b\\
&=(\mu*\lambda)*(\nu_{f^{-1}}*\delta_b)\\
&=\mu*\bigl(\lambda*(\nu_{f^{-1}}*\delta_b)\bigr)\\
&=\mu*\lambda=\mu.
\end{aligned}
$$
Thus, $\mu$ is generically transitive.
\end{proof}

\begin{cor}\label{cor:gt}
Let $\mu\in\mathfrak{M}_G(\FC)$ be a fim idempotent measure.
If $d_k(\mu)>0$ for some $k\in\mathbb{N}$, then $\mu$ is generically
transitive.
\end{cor}

\begin{proof}
Since every fim measure is fam (\cite[Remark~3.6]{CGK}), Theorem~\ref{thm:main} gives
definable subgroups $K\trianglelefteq R\leq G$ such that
$\mu(R)=1$, $[R:K]<\infty$ and $K$ is nilpotent of class at most $k$.
By \cite[Corollary~4.4]{HoffmannSOLVABLE}, every idempotent fim measure on $K$
is generically transitive. Then, by Theorem \ref{thm:finite-extension},
every idempotent fim measure on $R$ is generically transitive.

Viewed as a measure on $R$, $\mu$ remains fim (by Lemma \ref{lem:positive-conditioning}) and idempotent.
Hence, $\mu$, regarded as a measure on $R$, is
generically transitive. Consequently, it concentrates on its
right stabilizer in $R$, which is
$$\{r\in R:\mu*\delta_r=\mu\}=R\cap\Stabr(\mu),$$
where $\Stabr(\mu)$ is computed in $G$.
Hence $\mu$ concentrates on $\Stabr(\mu)$ and is generically
transitive on $G$.
\end{proof}

\printbibliography
\end{document}